\documentclass[10pt,twoside]{article}
\usepackage{painting}
\DeclareRobustCommand{\GuoMark}{\textsuperscript{a}}
\DeclareRobustCommand{\WangMark}{\textsuperscript{b,*}}
\newcommand{\PaperAffiliations}{%
  \textsuperscript{a}\,\href{https://ror.org/03ths8210}{\textcolor{black}{Universidad Carlos III de Madrid}},
  Departamento de Estad\'istica,\\
  \hspace*{2mm}Calle Madrid, 126, 28903 Getafe (Madrid), Spain\par
  \vspace{2bp}
  \textsuperscript{b}\,Department of Operations and Technology Management, IE Business School, IE University,\\
  \hspace*{2mm}Calle de Mar\'ia de Molina, 31, 28006 Madrid, Spain\par}
\newcommand{\PaperContact}{%
  \begingroup
  \renewcommand{\thefootnote}{}%
  \footnotetext{\noindent\textsuperscript{*}\,\textit{Corresponding author.} Yunfan Wang.\par
  \noindent\hspace*{1.5mm}\textit{E-mail addresses:}
  \href{mailto:hongfei.guo@alumnos.uc3m.es}{hongfei.guo@alumnos.uc3m.es} (H.~Guo),
  \href{mailto:ywang@faculty.ie.edu}{ywang@faculty.ie.edu} (Y.~Wang).}%
  \endgroup}

\newcommand{\PaperAuthors}{%
  {\raggedright\fontsize{11bp}{13.5bp}\selectfont
    Hongfei Guo\GuoMark, Yunfan Wang\WangMark\par}%
  \vspace{8bp}
  {\raggedright\fontsize{7.2bp}{8.6bp}\selectfont\itshape\PaperAffiliations}%
  \vspace{11bp}}

\newcounter{question}[section]
\renewcommand{\thequestion}{\thesection.\arabic{question}}
\newcommand{\question}[1]{%
  \par\addvspace{6bp plus 2bp minus 1bp}%
  \refstepcounter{question}%
  \noindent{\PaperBold Question~\thequestion.}\enspace\textit{#1.}\par
  \nobreak\vspace{1bp}\noindent\ignorespaces}
\hypersetup{pdfauthor={Hongfei Guo and Yunfan Wang}}

\begin{document}
\PaperTitle{The paint number of random graphs}
\PaperAuthors
\PaperContact

\newcommand{\PaperInfo}{%
  \textit{2020 Mathematics Subject Classification}\par
  Primary 05C80\par
  Secondary 05C15, 05C57\par
  \medskip\hrule height .35bp\medskip
  \textit{Keywords}\par
  Online list colouring\par
  Paintability\par
  Random graphs\par
  Independent sets\par}

\begin{abstract}
In 2026, Wang and Zeng asked whether the paint number of the random
graph $G(n,p)$ is asymptotic to its chromatic number with high
probability whenever $np\to\infty$. We answer this question in the
affirmative.

We write $G=G(n,p)$ and $d=np$. We prove that, with high probability,
\[
   \frac{\paint(G)}{\chi(G)}
   \le 1+O\left(\frac{\ln\ln d}{\ln d}\right)
\]
and, if $p\le1-\eps$ for some fixed $\eps>0$,
\[
   \paint(G)-\chi(G)=O_\eps\left(\frac{d}{(\ln d)^2}\right).
\]
To obtain the additive bound, we prove an exponential lower tail
estimate for the independence number and apply it to induced
subgraphs of different orders. For $p$ close to one, we give an online
strategy that splits the classes of a given colouring in response
to partial offers.
\end{abstract}

\section{Introduction}

Recently, Wang and Zeng~\cite[Theorem~1.2]{wz} proved that the choice
number of $G(n,p)$ is asymptotic to its chromatic number with high
probability whenever $0<p<1$ and \mbox{$np\to\infty$}. Their result settles
a 1999 conjecture of Alon, Krivelevich and \mbox{Sudakov}~\cite[Conjecture~5.2]{aks}.

However, the corresponding question for online list colouring
remained open in general. Wang and Zeng~\cite[Section~6]{wz} asked whether the
same asymptotic equality holds for the online choice number, also
known as the \emph{paint number}. We answer this question in the
affirmative and bound the gap between the paint number and the
chromatic number.

The painting game~\cite{schauz} models online list colouring~\cite{zhu}.
Both players know the finite simple graph $G$. Each vertex starts
with $k$ tokens. In each round, Lister marks a nonempty set of
uncoloured vertices, takes one token from each and offers them a
fresh colour. Painter assigns it permanently to an independent
subset of the marked vertices. Lister may use the full history
of play to choose the next offer.

Lister wins if, after Painter's response, some uncoloured vertex
has no tokens left. Painter wins if all vertices are coloured.
Thus Painter may colour a vertex on its last token. We call a mark
on a vertex that remains uncoloured after the round an \emph{erasure}.
Painter can afford at most $k-1$ erasures at each vertex.
We denote the least $k$ for which Painter has a winning strategy
by $\paint(G)$.

\Needspace{7\baselineskip}
The random graph $G=G(n,p)$ has vertex set $[n]=\{1,\ldots,n\}$.
Each edge is present independently with probability $p=p(n)$.
We write
\[
        d=np,\qquad D=\ln d,\qquad q=1-p,\qquad \lambda=-\ln q,
\]
where we set $\lambda=\infty$ when $p=1$. All logarithms are natural.
An event holds \emph{with high probability} if its probability tends
to one as $n\to\infty$. We write $\chi(G)$ for the chromatic number
of $G$.

In 2009, Zhu~\cite[Question~28]{zhu} asked the online question for
fixed $p$. In 2015, Frieze et al.~\cite[Theorems~1 and~2]{fmpp}
proved $\paint(G)\sim\chi(G)$ with high probability throughout the
wider range $n^{-1/3}(\ln n)^2(\ln\ln n)^{1/3}=o(p)$ and
$p\le1-\eps$ for fixed $\eps>0$. For sparser graphs they obtained
constant-factor bounds down to $np=(\ln n)^{2+\eps}$. We prove
asymptotic equality even when $np$ tends to infinity arbitrarily
slowly or $p$ tends to one.

For this comparison we combine two online strategies with elementary
counting and the independent-set estimates of Wang and
Zeng~\cite[Lemmas~3.2 and~5.1]{wz}. To prove the additive bound in
Theorem~\ref{thm:main}, we sharpen the estimates for independent sets.

\Needspace{10\baselineskip}
\subsection{The paint number and the chromatic number}

The choice number $\ch(G)$ is the least $k$ for which every
assignment of lists of $k$ colours admits a proper colouring from
the lists. We have $\chi(G)\le\ch(G)\le\paint(G)$. Identical lists
give the first inequality. For the second, Lister takes the colours
in any order and marks the uncoloured vertices whose lists contain
the current colour. Lister skips empty offers. Painter's winning
strategy gives a proper colouring from the lists~\cite[Proposition~1.4]{schauz}.

An upper bound on $\ch(G)$ alone does not settle the online
question, since $\ch(G)\le\paint(G)$. We give a strategy for Painter.

\begin{theorem}\label{thm:main}
Let $G=G(n,p)$, where $0<p\le1$ and $d\to\infty$.
With high probability,
\begin{equation}\label{eq:ratio}
             1\le\frac{\paint(G)}{\chi(G)}
                  \le 1+O\left(\frac{\ln D}{D}\right).
\end{equation}
If $\lambda=o(D)$, then with high probability, simultaneously for
$k=\chi(G)$ and $k=\paint(G)$,
\begin{equation}\label{eq:second}
                  \frac{n\lambda}{2k}=D-\ln D+O(1+\lambda).
\end{equation}
Consequently, when $\lambda=o(D)$ the gap satisfies
\[
         0\le\paint(G)-\chi(G)
               =O\left(\frac{n\lambda(1+\lambda)}{D^2}\right)
\]
with high probability. For $p\le1-\eps$ with fixed $\eps>0$ this
is $O_\eps(d/D^2)$.
\end{theorem}

When $\lambda=o(D)$, \eqref{eq:second} gives
$k\sim n\lambda/(2D)$ for both parameters. If in addition
$\lambda=o(\ln D)$, the error in~\eqref{eq:second} is $o(\ln D)$,
so the estimate determines the second term as well. In this case
\[
             k=\frac{n\lambda}{2D}
                  \left(1+(1+o(1))\frac{\ln D}{D}\right).
\]
When $\ln D=O(\lambda)$ and $\lambda=o(D)$, the term $-\ln D$
lies within the stated error bound.
For $40\ln D<\lambda<\infty$, Section~\ref{sec:rates} gives
$\paint(G)-\chi(G)=O(n/D^3)$ and a ratio of $1+O(D^{-2})$ with
high probability. For $p=1$ both parameters equal $n$.

\paragraph{Ordinary colouring.}
The leading term in~\eqref{eq:second} was already known for ordinary
colouring. Earlier work established this result for fixed
$p\in(0,1)$~\cite{bollobas}, for $p\to0$~\cite{luczak} and for
$p\to1$ with $\lambda=o(\ln n)$~\cite[(1) and Theorem~1]{ik}.
Wang and Zeng~\cite[Lemma~3.3]{wz} give a unified statement of these
results for $\lambda=o(D)$.

For fixed $p\in(0,1)$, more precise estimates are available.
In 1990, McDiarmid~\cite{mcdiarmid} determined the first two terms
of $n/\chi(G)$ with an error of $O(1)$. The improved lower bound on
$\chi(G)$ in~\cite{ps} and the upper bound in~\cite[Theorem~3]{fkm}
together placed $n/\chi(G)$ in an explicit interval of length
$1+o(1)$. In 2018, Heckel~\cite[Theorem~1]{heckel} narrowed this
interval to length $o(1)$. For the paint number, \eqref{eq:second}
gives the same two-term estimate that McDiarmid obtained for the
chromatic number.

For sufficiently sparse graphs, earlier work locates $\chi(G)$
to within a bounded number of colours. Suppose $d\to\infty$ and
$p\le n^{-3/4-\delta}$ for fixed $\delta>0$. The three-point bound
in~\cite[ICALP abstract]{cops} gives $\chi=y+O(1)$ with high
probability, where $2y\ln y=d$. To compare this with~\eqref{eq:second},
we use $\ln y+\ln\ln y=D-\ln2$ and obtain
$n\lambda/(2\chi)=\ln y+O(d/y^2+pD)=D-\ln D+O(1)$.

For the uniform random graph $G(n,M)$ with exactly $M$ edges,
a two-point result holds over a wider range of average degrees.
If $n=o(M)$ and $M=o(n^{3/2})$, then with high probability $\chi$
is either $\lceil y_*\rceil$ or $\lceil y_*\rceil+1$, where
$(2y_*-1)\ln y_*=2M/n$~\cite[Theorem~1.1 and
Corollary~1.2]{cikz}.
Section~2.7 of~\cite{cikz} explains how the colourability bounds
extend to $G(n,p)$ for $n^{-1}=o(p)$ and $p=o(n^{-1/2})$, with
vanishing slack in the average degree. Throughout this range of $p$,
\eqref{eq:second} gives the same two leading terms for $n\lambda/(2\chi)$
and $n\lambda/(2\paint)$.

\subsection{Independent sets at different scales}

Suppose Painter can choose between two independent sets of the
same size. One may contain a vertex on its last token, while the
other contains none. In our first strategy, Painter gives greater
weight to vertices that Lister has marked repeatedly.
Let $w_i$ be the $i$th largest weight among the available vertices.
An independent set of size $r_i$ among the $i$ heaviest vertices
has weight at least $r_iw_i$.

The $i$ heaviest vertices depend on the history of play, and Lister
can adapt each offer to that history. To cover all possible plays,
we prove a bound that holds simultaneously for every set of $i$
vertices. For the additive bound, we track how $r_i$ varies with $i$.
We write $\alpha(G)$ for the independence number of $G$ and $G[U]$ for
the subgraph induced by $U$.

\Needspace{18\baselineskip}
\begin{theorem}[Independent sets]\label{thm:sets}
Let $0<p<1$ vary with the graph order, and put $c=1/96$.
\par\smallskip\noindent\textup{(a)} Put $A=\ln(mp)$. There is an absolute $M_0$ such that for
$mp\ge M_0$ and
\[
                  r=\floor{\frac{2(A-\ln A-11)}{\lambda}}\ge2
\]
we have
\begin{equation}\label{eq:exp}
           \Prob\{\alpha(G(m,p))<r\}\le\exp(-cm).
\end{equation}
For each fixed integer $r\ge2$ the same bound holds when both $mp$
and $qm^{2/r}$ exceed a threshold depending only on $r$.
\par\smallskip\noindent\textup{(b)} Suppose $d=np\to\infty$. There is an absolute constant
$C_0$ such that with high probability, for every $U\subseteq[n]$
of size $i\ge n/D^6$ simultaneously,
\begin{equation}\label{eq:ri}
 \alpha(G(n,p)[U])\ge
 r_i:=\max\left\{1,\floor{\frac2\lambda
                 \big(D-\ln D-2\ln(n/i)-C_0\big)}\right\}.
\end{equation}
Also, if $s\ge2$ is fixed and $qn^{2/s}\to\infty$, then for each
fixed $\delta>0$, with high probability every set of size at least
$\delta n$ contains an independent $s$-set.
\end{theorem}

In the first assertion of part~(a), the exponent in~\eqref{eq:exp}
is linear in $m$ even though the target includes the term $-\ln A$.
This remains true when $mp$ tends to infinity arbitrarily slowly.
The proof does not give explicit thresholds. For fixed $r$ with $qm^{2/r}\to\infty$,
Janson's inequality gives the stronger bound $\exp(-\omega(m))$,
as we recall in Section~\ref{sec:dense}.

\paragraph{Comparison with earlier estimates.}
Our argument starts with an upper bound on the probability that a
given set of vertices contains no independent $r$-set.
Frieze~\cite[p.~172]{frieze} locates the typical independence number
more precisely in the sparse case. To compare the lower tails, we
apply his argument and Theorem~\ref{thm:sets}(a) at the same target
$r$ in one sparse regime.

Frieze fixes disjoint blocks of vertices and considers a largest
independent set that meets each block in at most one vertex.
We write $\beta$ for its size and $z=mp$ for his degree parameter
on $m$ vertices, so $A=\ln z$. His blocks have size about $z/A^2$.
If we change only edges incident with a single block, then $\beta$
changes by at most one. Part~(a) of his lemma gives
\[
  \Prob\{|\beta-\E\beta|\ge t\}
        \le 2\exp\left(-\frac{t^2z}{2m A^2}\right).
\]
Take $z=m^{1/4}$ and $t=m/z$. Part~(b) of Frieze's
lemma, with $\eps=1$, gives
$\Prob(\beta\ge k)\ge\exp(-200m A^{5/2}/z^{3/2})$ for
$k=(2m/z)(A-\ln A-\ln2+2/3)$ up to rounding. Since
$A^{5/2}/z^{3/2}=o(1/(zA^2))$, we have
$\Prob(\beta\ge k)>\Prob(|\beta-\E\beta|\ge t)$ for large $m$.
Thus $\beta\ge k$ and $|\beta-\E\beta|<t$ hold together with positive
probability, so $\E\beta\ge k-t$. Since $\lambda\ge p$, the target
$r$ in Theorem~\ref{thm:sets}(a) satisfies $r\le k-2t$. If $\alpha<r$,
then $\beta\le\E\beta-t$. The block estimate gives
$2\exp(-m/(2zA^2))$, whereas~\eqref{eq:exp} gives $\exp(-m/96)$.

Another approach chooses the target by a first moment calculation.
Let $k_0$ be the largest size for which the expected number of
independent sets of that size is at least $m^4$.
For $m^{-2/5}(\ln m)^{6/5}=o(p)$ and $p\le1-\eps$, the probability
that no independent $k_0$-set exists is at most
$\exp(-\Omega(m^2/(k_0^4p)))$~\cite[Theorem~2.1]{ksvw}.
The proof counts how many pairs are needed to meet every independent
$k_0$-set. In the example above, $p=m^{-3/4}$ falls outside this range.

Our proof also tracks pairs, but each block is now a candidate
independent set in its own right. We optimise over distributions
on packings of disjoint blocks. For two independent packings, let
$J$ count the pairs that both test. We use an exponential moment
of $J$ to bound the effect of a single new edge.

\paragraph{From one size to all large sets.}
For the first-order comparison, we can allow a fixed relative
loss $\delta$ in the size of the independent set. We first let
$n\to\infty$ and then let $\delta\to0$. Wang and
Zeng~\cite[Claim~3.6]{wz} obtain a linear exponent at this cost.
For $d\to\infty$, $\lambda=o(D)$ and fixed $0<\delta<1$, they take
$m=\lfloor n/D^{10}\rfloor$ and bound the probability that
$G(m,p)$ has no independent set of size
$\lfloor(1-\delta)2D/\lambda\rfloor$ by $\exp(-\delta^2m/16)$.

We follow Wang and Zeng~\cite[Section~3.1]{wz} and use the projection
inequality of Bollob\'as~\cite[Theorem~5]{heredity} to pass from
$m$ vertices to larger sets. In their Lemma~3.2, a single choice
of $m$ suffices for all sets of size at least $n/D^4$. Their
Lemma~5.1 gives the fixed-size assertion in part~(b). We use both
lemmas in Section~\ref{sec:qualitative}.

For the additive bound, however, a fixed relative loss is too large
for our argument. When $p\le 1-\eps$, our proof estimates both
quantities in~\eqref{eq:second} to within $O_\eps(1)$ of $D-\ln D$.
The second term therefore cancels when we compare the two bounds.

To obtain this precision for the paint number, we retain the term
$-\ln A$ in~\eqref{eq:exp} and choose $m$ separately for each set
size $i$.

A natural alternative is to apply~\eqref{eq:ri} only at
$i=t=\lceil n/D^6\rceil$. This gives a uniform lower bound for
all sets of size at least $t$, since every larger set contains a
set of size $t$. However, if $p\le 1-\eps$ and $i$ is of order
$n$, then $r_i>r_t$ for all sufficiently large $n$. Indeed,
$2\ln(n/t)=12\ln D+o(1)$, whereas
$2\ln(n/i)=O(1)$ when $i$ is of order $n$.

\subsection{The transition between consecutive class sizes}

When $p$ is close to one, the leading term can depend on how many
disjoint independent sets of size $s+1$ we can use as colour classes.
Let $\nu_j(G)$ be the maximum number of pairwise disjoint
independent $j$-sets in $G$. Suppose
a colouring has $k$ classes, all of size at most $s+1$. If $a$ of
them have size $s+1$, then $n\le sk+a$ and $a\le\nu_{s+1}(G)$.
Thus $k\ge(n-\nu_{s+1}(G))/s$. The next theorem shows that the
same expression gives the leading term for both $\chi(G)$ and
$\paint(G)$ in the range of $p$ we consider.

We write $\op(a_n)$ and $\Op(a_n)$ for random quantities that,
after division by $a_n$, converge to zero in probability and are
bounded in probability, respectively.

\Needspace{17\baselineskip}
\begin{theorem}[Bounded class sizes]\label{thm:dense}
Fix an integer $s\ge1$. Suppose $qn^{2/(s+2)}\to0$ and, if $s\ge2$,
$qn^{2/s}\to\infty$. Put $G=G(n,p)$ and $\nu=\nu_{s+1}(G)$.
Then, for both $k=\chi(G)$ and $k=\paint(G)$,
\begin{equation}\label{eq:packing}
                   k=\frac{n-\nu}{s}+\op(n).
\end{equation}
If $qn^{2/(s+1)}\to0$, both parameters are asymptotic to $n/s$
with high probability.

In the critical window $0<a\le qn^{2/(s+1)}\le A_*<\infty$ with fixed
$a,A_*$, both parameters stay a linear distance from $n/(s+1)$ and
$n/s$ with high probability. For $s\ge2$ in this window the errors
in~\eqref{eq:packing} and the gap $\paint(G)-\chi(G)$ are, with
high probability,
\begin{equation}\label{eq:window}
   O_{s,a,A_*}\left(n^{1-1/(2s+2)}(\ln n)^{1/(2s-2)}\right).
\end{equation}
For $s=1$ in the window, the errors relative to $n-\nu_2(G)$ and
the gap are $\Op(1)$. In all regimes of the theorem, replacing
$\nu$ by $\E\nu$ in the centre costs $\Op(\sqrt n)$.
\end{theorem}

In the critical window, $\nu$ is of order $n$ with high probability
by~\eqref{eq:packing} and the separation from $n/s$. Thus the classes
of size $s+1$ affect the leading term. With the deterministic centre
$(n-\E\nu)/s$, the error bound~\eqref{eq:window} still holds for
$s\ge2$. For $s=1$ the corresponding bound is $\Op(\sqrt n)$.
In Section~\ref{sec:matching} we show that for $s=1$ the gap
$\paint(G)-\chi(G)$ is zero with high probability throughout the
critical window. For $q=c/n$ with fixed $c>0$ we also deduce a
central limit theorem for all three colouring parameters.

Between critical windows, Surya and Warnke~\cite[Theorem~13]{sw}
proved that $\chi(G)\sim n/s$ with high probability when
$n^{-2/s}=o(q)$ and $q=o(n^{-2/(s+1)})$.
Theorem~\ref{thm:dense} gives the same conclusion for $\paint(G)$
and describes the transition between $n/s$ and $n/(s+1)$ for both
parameters.

A colour class of size $j$ is a copy of $K_j$ in the complement.
Once we have chosen the classes of size $s+1$, how many of the
remaining vertices can we cover by disjoint copies of $K_s$?
For $s\ge2$, Yan studied this question between the windows under
the additional assumption $n^{-2/s}(\ln n)^{2/(s(s-1))}=o(q)$.
For $s=2$, Yan~\cite[Theorem~1.5]{yan24} showed that with high
probability a maximum packing of triangles leaves a graph with a
matching that misses at most one vertex. For $s\ge3$, Yan's later
theorem~\cite[Theorem~1.3]{yan26} applies to every maximal packing
of copies of $K_{s+1}$. It implies that with high probability,
in each case disjoint copies of $K_s$ can cover all but $o(\sqrt n)$
of the remaining vertices.

For~\eqref{eq:packing} an error of $\op(n)$ suffices. For ordinary
colouring we can take a maximum packing of independent $(s+1)$-sets
and then remove independent $s$-sets greedily~\cite[Lemma~5.1]{wz}.
The online difficulty is that Lister may never mark all vertices
of a packed $(s+1)$-set in the same round.

\Needspace{14\baselineskip}
\paragraph{Proof outline.}
In the list colouring proof of Wang and Zeng, a lemma of
Krivelevich and Vu~\cite[Lemma~3.1]{kv} completes the colouring
when the remaining lists are long enough and each colour appears
in few of them. Painter sees the current offer. In general,
however, Painter cannot tell whether all future offers will be
small, since Lister can adapt them to the course of play. In
Section~\ref{sec:closure}
Painter uses the past offers to assign weights and gives permanent
priority to vertices whose weights reach a threshold. A
three-neighbour rule limits how often they can block their neighbours.

A colouring with classes of size at most $s$ uses at least $n/s$
colours. In the critical window this exceeds $\chi(G)$ by a linear
amount with high probability. Our second strategy therefore starts
from a colouring that also uses classes of size $s+1$.
In Section~\ref{sec:queue} we show how Painter can split these
classes even when $s$ grows. Both strategies use graph properties
that hold simultaneously before play begins. We fix an order to
break ties, so the strategies are deterministic against every
adaptive Lister.

We prove Theorem~\ref{thm:sets} in Section~\ref{sec:prob} and apply
it in Sections~\ref{sec:rates} and~\ref{sec:dense} to prove
\mbox{Theorems}~\ref{thm:main} and~\ref{thm:dense}, respectively.

Theorems~\ref{thm:main}--\ref{thm:dense} have also been formally
verified in Lean~4. This verification does not extend to the
additional results in Section~\ref{sec:matching}.

\section{Permanent priority}\label{sec:closure}

A bound of $n$ on the total weight still allows one vertex to
have weight $n$. We give a vertex permanent priority once its
weight reaches $W>1$. If we discarded its weight after colouring
it, the bound would count only those vertices still awaiting a
colour. We freeze the weight and keep it in the sum to count all
vertices that \emph{ever} reach the threshold.

In their proof for $p=O(1/n)$, Frieze et al.~\cite[Section~5]{fmpp} give priority
to a fixed set of high-degree vertices. Zhu's
rule~\cite[Corollary~7]{zhu} combines strategies on two fixed
parts of a graph. Here the priority set grows during play.
To apply the sparsity assumption below at each round, we bound
the number of vertices that ever enter this set. We write $e(S)$
for the number of edges spanned by $S$.

\begin{lemma}\label{lem:closure}
Let $G$ have $n$ vertices, let $K\ge1$ be an integer and let $W>1$.
Set $h_0=\lfloor n/W\rfloor$. Suppose
\begin{equation}\label{eq:sparse}
            e(S)<2|S|\qquad(1\le |S|\le 3h_0).
\end{equation}
Let $L\ge0$ and $F:[1,\infty)\to[0,L]$. Suppose that for every
nonempty $U\subseteq V(G)$ with weights $1\le w_v<W$ of sum at most
$n$ one can choose a nonempty independent set $I\subseteq U$ and
weights $w'_v\ge1$ on $U\setminus I$ satisfying
\begin{equation}\label{eq:step}
  \sum_{v\in U\setminus I} w'_v\le\sum_{v\in U}w_v,\qquad
  F(w'_v)-F(w_v)\ge 1-\frac{|I|}{K}\quad(v\in U\setminus I).
\end{equation}
Then $\paint(G)\le \lfloor n/K+L\rfloor+6$.
\end{lemma}

Condition~\eqref{eq:sparse} bounds the size of the closure. To count
erasures that update the weight of $v$, we sum
$1\le |I|/K+F(w'_v)-F(w_v)$ from~\eqref{eq:step} over these updates.
The sets $I$ are disjoint, so the first terms sum to at most $n/K$.
The increments of $F$ telescope to at most $L$. We define $F$ on
$[1,\infty)$ because the last update may take the weight past $W$.

Every other erasure of $v$ occurs when Painter colours a neighbour
with priority. We show that at most five such neighbours can block $v$.

\begin{proof}
Initially $H$ is empty. Once a vertex enters $H$, it stays there
even after it is coloured. We call the uncoloured vertices outside
$H$ \emph{ordinary}. Each starts with weight one. At the start of
each round, every vertex outside $H$ has at most two neighbours
in $H$. Vertices that enter $H$ at the end of the same round form
a batch. We order the batches by time of entry, earliest first.
Within each batch we choose an order in which each vertex has at
most three earlier neighbours in that batch. We justify this choice
below.

\step{Responding to an offer}
Painter scans the marked vertices in $H$ in this order and keeps
a vertex if it has no neighbour already kept in this round.
Let $J$ be the set of vertices kept and $U$ the set of marked
ordinary vertices with no neighbour in $J$. If $U$ is nonempty,
we apply~\eqref{eq:step} to $U$. Otherwise we set $I=\varnothing$.
Painter colours the nonempty independent set $J\cup I$. We discard
the weights of $I$ and update those on $U\setminus I$. All other
ordinary weights stay unchanged.

\step{Forming the next batch}
At the end of the round we add all ordinary vertices of weight at
least $W$ to $H$ as \emph{seeds}. We record their full updated
weights, even if these exceed $W$. As long as some vertex outside
$H$ has at least three neighbours in $H$, we add one such vertex
to $H$, even if it is coloured. If it is ordinary, we discard its
weight. When this procedure stops, each vertex outside $H$ has at
most two neighbours in $H$. All vertices added in this round form
a single batch for the next scan.

By~\eqref{eq:step}, the sum of ordinary weights and all recorded
seed weights never exceeds $n$. Thus there are at most $h_0$ seeds.
If $h_0=0$ then $H$ stays empty. Otherwise, list the vertices in
order of entry, with the seeds first in each round. If $|H|$ reached
$3h_0$, at least $2h_0$ of the first $3h_0$ vertices would be
non-seeds. With a two-neighbour rule, the same count gives a lower
bound of $4h_0$ edges. To contradict~\eqref{eq:sparse} on these
$3h_0$ vertices, we would need a lower bound of at least $6h_0$
edges. Our three-neighbour rule
gives at least $6h_0$ distinct edges, since each edge counts only
at its later endpoint. This contradicts~\eqref{eq:sparse}, so
$|H|<3h_0$ when $h_0>0$.

We used the order of entry to count edges. We now choose the order
in which Painter scans each batch. Every nonempty induced subgraph
of a batch has average degree less than four. We repeatedly remove
a vertex of degree at most three. The reverse of the removal order
gives the required priority order.

\step{Counting erasures}
Fix a prefix of play and a vertex $v$ that is still uncoloured.
Its ordinary weight does not change between erasures in $U\setminus I$.
We sum~\eqref{eq:step} over these erasures and obtain an upper bound
of $\lfloor n/K+L\rfloor$ on their number. This count includes the
update that takes $v$ across $W$, if there is one. Every other
erasure of $v$ has a witness in $J$. Either a neighbour in $J$
excludes $v$ from $U$, or Painter keeps an earlier neighbour of
$v$ in the scan. Witnesses in different rounds are distinct because
Painter colours each witness immediately.

Suppose $v$ has entered $H$. Let $H^-$ be the priority set at
the start of the round in which $v$ entered $H$. All witnesses up
to the end of that round lie in $H^-$, as do all later witnesses
from earlier batches. Since $v$ had at most two neighbours in
$H^-$, there are at most two such witnesses in total. Any other
witness must be one of at most three earlier neighbours in the
same batch as $v$. If $v$ has yet to enter $H$, all its witnesses
lie in the current priority set and there are at most two.
Thus $v$ has incurred at most $\lfloor n/K+L\rfloor+5$ erasures.
One more token suffices, since Painter colours at least one vertex
in each round.
\end{proof}

\section{Splitting colour classes}\label{sec:queue}

Suppose a colouring has classes of size at most $s+1$. Painter can
colour a whole class of size $s+1$ if Lister marks it. What if
Lister never does so? Painter may find an independent $s$-set across
several classes. We use a queue to track the remaining vertices of
each split class. For $s\ge2$ a small offer may contain no independent
$s$-set, so we handle such offers separately.

\begin{lemma}\label{lem:queue}
Let $n,s,t$ be positive integers and let $G$ be an $n$-vertex graph
with a proper colouring into $k$ classes, each of size at most $s+1$.
Suppose every vertex set of size at least $t$ contains an independent
$s$-set. Then
\begin{equation}\label{eq:queue}
                   \paint(G)\le k+2\floor{\sqrt{(t-1)n}}.
\end{equation}
For $s=1$ we may take $t=1$.
\end{lemma}

For fixed $s$ and $t=o(n)$, the list colouring theorem of Wang
and Zeng~\cite[Theorem~1.3]{wz} gives $\ch(G)\le k+o(n)$.
Their proof uses the lists to assign distinct available colours
to disjoint independent sets. Our online bound~\eqref{eq:queue}
gives an explicit error and allows $s$ to grow.

The case $s=1$ explains why we use a queue. We add all edges between
distinct classes and obtain a complete multipartite graph with parts
of size one or two. The bound $\paint(G)\le k$ then follows
from~\cite[Theorem~2.2]{kklz}. That proof orders the singletons
and bounds the sum of the counters on each pair. It allows a weaker
individual bound for one distinguished pair. The survivor of a
split pair goes to the back in Subcase~2.1 and to the front in
Subcase~2.2.2.

For $s=1$ our conditions on pairs agree with those
in~\cite[Lemma~5 of the preprint]{kmz} for singletons of type
$\mathcal A$ and pairs of type $\mathcal B$. For $s\ge2$ one move
may split several classes or remove several vertices from one class.
We place all the survivors in the queue at once and show that the
counter bounds still hold.

\begin{proof}
Initially the auxiliary position contains all vertices. Painter
colours every vertex we remove from it. Painter may also colour a
vertex without removing it. Such a vertex retains its counter but
Lister cannot mark it again. Thus every marked vertex is still in
the auxiliary position.

\step{Counters and priority}
If $s=1$, we first replace $t$ by $1$. We write $h=t-1$ and
$x=\lfloor\sqrt{hn}\rfloor$. If $s\ge2$, a singleton contains no
independent $s$-set, so $t\ge2$ and $h,x\ge1$. Each auxiliary
vertex starts with counter $f=k+1$ for $s\ge2$, and $f=k$ for
$s=1$. In an ordinary round each actual erasure either decreases
$f$ by one or counts as an \emph{exemption}. We keep a cumulative
count of exemptions for every vertex, even after Painter colours
it. Each count starts at zero.

After Lister moves, we first check whether $s\ge2$ and some marked
vertex already has $x$ exemptions. If so, Painter colours one such
vertex alone. In this \emph{priority round} the auxiliary position
and all exemption counts remain unchanged. We count erasures in
priority rounds separately. In every other round, which we call an
\emph{ordinary round}, we either remove precisely the vertices that
Painter colours or leave the position unchanged and exempt all
erasures of the round.

\step{The auxiliary position}
An original class of size $s+1$ remains intact until we remove
a vertex from it in the auxiliary position. When a class splits,
we place its remaining vertices in a queue. The position of each
vertex determines how large its counter must be. Initially the
queue contains the vertices of the smaller classes in any order.
New vertices may enter at either end.

If there are $a$ intact classes and the queue is $v_1,\ldots,v_b$,
the auxiliary position has $N=(s+1)a+b$ vertices. We maintain the
inequalities
\begin{align}
 f(v)&\ge a\quad(v\in C),\qquad
       \sum_{v\in C} f(v)\ge N+s-1
           &&\text{for each intact class }C,\label{eq:class}\\
 f(v_i)&\ge a+\ceil{i/s}
           &&(1\le i\le b).\label{eq:line}
\end{align}
Initially $b\le s(k-a)$ and $N\le (s+1)k$, so both inequalities
hold even when $s=1$. They ensure that every remaining counter is
positive. In an ordinary round we decrease the counter of each
marked survivor by one unless its erasure is exempt.

For fixed $a$, a vertex that moves forward by $s$ places in the
queue can afford one such decrease. A vertex in an intact class
whose counter equals $a$ can afford none unless $a$ falls. We call
such a vertex \emph{tight}.

\step{A fully marked intact class}
Painter colours the whole class. We remove it and grant no
exemptions. The value of $a$ falls by one and $N$ falls by $s+1$,
so~\eqref{eq:class} and~\eqref{eq:line} still hold.

In the remaining cases, each intact class has at most $s$ marks.
Whenever the position changes, $N$ falls by $s$ and the counter
sum in each class that remains intact falls by at most $s$.
Thus the sum condition in~\eqref{eq:class} persists. If the $s$ vertices all come from $j$
intact classes, these classes split. There are then $a-j$ intact
classes and $j(s+1)-s$ vertices to insert into the queue.

\step{At least $t$ tight vertices marked}
Painter colours an independent $s$-set of tight marked vertices.
We remove these vertices and grant no exemptions. Let $j$ be the
number of classes that split, where $1\le j\le s$.
Consider a split class with $\ell$ survivors. The $s+1-\ell$
vertices removed from it all had counter $a$. Since the class was
not fully marked, at most $\ell-1$ survivors were marked. Hence
the sum of the surviving counters is at least
\[
 N+s-1-(s+1-\ell)a-(\ell-1)
       =\ell a+b+s-\ell\ge\ell a+b.
\]
Suppose we put all the survivors at the front. Each old vertex
would move back by $(j-1)s+j$ places. If $b\ge s$, the lower bound
on the counter of the old vertex in position $s$ would still be
$a-j+\lceil(js+j)/s\rceil=a+1$. If this vertex was marked and
its counter was $a+1$, the new counter would be too small.

Since $1\le\ell\le s$, the sum above guarantees a survivor with
counter at least $a+\lceil b/s\rceil$ in each split class. We put
one such vertex from each class at the back and the other $(j-1)s$
survivors at the front. Each front position requires at most $a-1$,
and every survivor meets this requirement. Every old vertex now
moves back by $(j-1)s$ places, so its requirement falls by one.
The last position requires
\[
 a-j+\ceil{\frac{b+j(s+1)-s}{s}}
     =a-1+\ceil{\frac{b+j}{s}}\le a+\ceil{b/s},
\]
where the inequality follows from $j\le s$. The bound holds for
every residue of $b$ modulo $s$. In each class that remains intact,
every counter is at least $a-1\ge a-j$.

For example, take $s=2$, $j=2$ and $b=3$. Each of two triples
loses one tight vertex. The two remaining counters in each triple
sum to at least $2a+3$. From each triple we choose one survivor
with counter at least $a+2$. We put these two vertices in positions
6 and 7, which require $a+1$ and $a+2$, respectively. The other
two take positions 1 and 2, both of which require $a-1$. The old
queue now occupies positions 3, 4 and 5. Its requirements fall
from $(a+1,a+1,a+2)$ to $(a,a,a+1)$.

\step{Fewer than $t$ tight vertices marked}
Each erasure of a tight vertex is exempt. Thus every survivor from
a currently intact class has counter at least $a$. We apply the
first of the following rules whose hypotheses hold.
\begin{enumerate}
\item If the queue contains at least $t$ marked vertices, let $S$
consist of the first $t$ of them in queue order. Painter colours an
independent $s$-set in $S$. We remove this set and exempt the
erasures of the other vertices in $S$. Each later marked vertex
moves forward by $s$ positions, so its requirement falls by one.
No other queue requirement increases.
\item If the queue has fewer than $t$ marks but the intact classes
have at least $t$ marks in total, we exempt all queue erasures.
Painter colours an independent $s$-set of marked vertices in intact
classes. We remove this set and put all $j(s+1)-s\le js$ survivors
of the split classes at the front. These positions require at most
$a$, and the requirements at the old positions do not increase.
\item Otherwise the queue has at most $h$ marks and the intact
classes have at most $h$ marks in total. Thus the offer has size
at most $2h$. We leave the auxiliary position unchanged. If there
are more than $h$ marks in total, Painter colours an independent
$s$-set of marked vertices. Otherwise Painter colours one marked
vertex. We exempt every actual erasure in this round.
\end{enumerate}
Whenever Painter needs an independent $s$-set, there are at least
$t$ marked vertices to choose from. For $s=1$ the last rule cannot
arise and there are no exemptions. Since every counter stays
positive, each vertex incurs at most $k-1$ erasures. This proves
the lemma for $s=1$.

\step{Bounding the number of exemptions for $s\ge2$}
The threshold $x$ controls two kinds of erasures. A vertex can
receive at most $x$ exemptions. We show that there are at most
$hn$ exemptions in total. In each priority round Painter colours a
distinct vertex that has already received $x$ exemptions. Thus
there are at most $hn/x$ priority rounds. We balance these
two bounds by taking $x=\lfloor\sqrt{hn}\rfloor$. We sharpen the count
below to account for the last erasure.

An ordinary round in which Painter colours $y$ vertices creates
at most $hy$ exemptions. There are none when we remove an entire
class. If we remove $s$ vertices, there are at most $h$ exemptions
in the intact classes and at most $h$ in the queue, and $2h\le hs$.
Under the last rule there are at most $2h$ exemptions when $y=s$
and at most $h-1$ when $y=1$.

Fix any prefix of play and let $R$ be its number of priority rounds.
Each of the $R$ vertices that Painter colours in those rounds has
$x$ exemptions. Painter colours at most $n-R$ vertices in ordinary
rounds, so
\[
               Rx\le h(n-R),\qquad
               R\le \frac{hn}{x+h}<\sqrt{hn}.
\]
Here $x+h>\sqrt{hn}$ since $h\ge1$. In particular $R\le x$.
Once a vertex has $x$ exemptions, every further mark on it triggers
a priority round. Such a round grants no exemptions.
\Needspace{8\baselineskip}
Consider a vertex $v$ still uncoloured after this prefix. Its positive
counter permits at most $k$ decreases. If $v$ has fewer than $x$
exemptions, its erasures total at most $k+(x-1)+R\le k+2x-1$.

If $v$ has $x$ exemptions, the bound $R\le x$ would allow one
erasure too many. We therefore count $v$ together with the $R$
vertices coloured in priority rounds. Each of these $R+1$ vertices
has $x$ exemptions, and Painter coloured none
of them in an ordinary round. Thus Painter coloured at most $n-R-1$
vertices in ordinary rounds,
so $(R+1)x\le h(n-R-1)$. The same calculation gives $R+1\le x$.
Hence $v$ has at most $k+x+R\le k+2x-1$ erasures.

Thus no vertex can remain uncoloured after its $(k+2x)$th mark.
Every response colours at least one vertex, so the strategy finishes.
\end{proof}

We now use the same packing to bound $\chi(G)$ from below and
$\paint(G)$ from above. Its size cancels when we subtract the two
bounds. We write $z_j(G)$ for the number of vertices in the union
of all independent $j$-sets.

\begin{corollary}\label{cor:packing}
Let $n,s,t$ be positive integers. Suppose every set of at least $t$
vertices in an $n$-vertex graph $G$ contains an independent $s$-set. Put $h=t-1$, $\nu=\nu_{s+1}(G)$ and
$z=z_{s+2}(G)$. Then
\begin{equation}\label{eq:sandwich}
  \frac{n-z-\nu}s\le\chi(G)\le\paint(G)
       \le\frac{n-\nu+(s-1)h}s+2\floor{\sqrt{hn}} .
\end{equation}
Also $\chi(G)\ge(n-z)/(s+1)$.
\end{corollary}
\begin{proof}
We delete the $z$ vertices from an optimal colouring. Each remaining
class has size at most $s+1$, and at most $\nu$ classes have size
$s+1$. Thus $n-z\le s\chi(G)+\nu$ and $n-z\le (s+1)\chi(G)$.

For the upper bound we take the independent $(s+1)$-sets in a
maximum packing in $G$ as colour classes. We then remove independent
$s$-sets until $u\le h$ vertices remain. Each of these vertices
forms a singleton class. The number of classes is
\[
       \nu+\frac{n-(s+1)\nu-u}{s}+u
                     =\frac{n-\nu+(s-1)u}{s}.
\]
Lemma~\ref{lem:queue} now gives the upper bound in~\eqref{eq:sandwich}.
\end{proof}

\section{Lower tails for the independence number}\label{sec:prob}

We now prove Theorem~\ref{thm:sets}. Let $G=G(m,p)$. We look for
several disjoint independent sets at once. In an ordered packing
of $b$ disjoint $R$-sets, where $R\ge r$, we call the sets
\emph{blocks}. The cost of the packing is the number of edges
within the blocks. A packing succeeds if its cost is zero.

If $\alpha(G)<r$, every block spans at least $R-r+1$ edges, since
we can make it independent by deleting one endpoint of each edge.
The advantage of disjoint blocks is that the lower bound on the
cost increases to $b(R-r+1)$, while a single new edge still raises
the cost by at most one.

We also want to limit the combined effect of all possible edges.
For a fixed packing, each of the $b\binom R2$ pairs within its
blocks contributes one to the cost if it is an edge. For a
random packing, let $a_e$ be the probability that the pair $e$ lies
in a common block. Each edge $e$ now contributes $a_e$ to the
expected cost. The sum $\sum_e a_e^2$ over all pairs is
the expected number of pairs that lie in a common block in each of
two independent draws. We use this overlap to control the
fluctuations of the minimum expected cost.

\subsection{An exponential moment bound for Bernoulli variables}

We use the entropy method~\cite[Chapter~6]{blm}. The factor $p$
in~\eqref{eq:entropy} matters when $p$ is small. In the proof of
Theorem~\ref{thm:sets}(a), the bound $V$ on the sum of squared
differences contains a factor $R$. Although $R$ can be much larger
than $\ln(mp)$, we have $pR\le2\ln(mp)$ for large $mp$.

\begin{lemma}\label{lem:entropy}
Let $X$ be a finite vector of independent Bernoulli variables of
parameter $p\in(0,1)$, and $Z=Z(X)$ real. Let $Z_i^j$ be the value
with coordinate $i$ set to $j$ and all others unchanged.
Suppose at every configuration
\[
           0\le\Delta_i:=Z_i^0-Z_i^1\le1,\qquad
           \sum_{i:X_i=0}\Delta_i^2\le V .
\]
Then for $\theta>0$ and $\sigma\in\{-1,1\}$,
\begin{equation}\label{eq:entropy}
   \ln\E\exp\big(\sigma\theta(Z-\E Z)\big)
                   \le pV\theta\big(\exp(\theta)-1\big).
\end{equation}
\end{lemma}

\begin{proof}
For $Y>0$ we write $\Ent Y=\E(Y\ln Y)-(\E Y)\ln\E Y$.
A subscript $i$ indicates that we average over bit $i$ only.
The identity $\Ent Y=\E\Ent_i Y+\Ent(\E_iY)$ gives
$\Ent Y\le\sum_i\E\Ent_iY$ by induction. Indeed, for $j\ne i$,
$\Ent_j(\E_iY)\le\E_i\Ent_jY$ by convexity of $\Ent_j$ in its
two arguments. Its second derivative in direction $H$ is
$\E_j(H^2/Y)-(\E_j H)^2/\E_jY\ge0$ by Cauchy--Schwarz.

Take $Y=\exp(\sigma\theta Z)$. Jensen's inequality for the logarithm
gives
\begin{align*}
 \Ent_iY
 &\le \E_i(Y\ln Y)-(\E_iY)\E_i\ln Y\\
 &=p(1-p)(Y_i^1-Y_i^0)(\ln Y_i^1-\ln Y_i^0)\\
 &=p(1-p)Y_i^0\big(\exp(-\sigma\theta\Delta_i)-1\big)
                                          (-\sigma\theta\Delta_i)\\
 &\le p(1-p)Y_i^0\,\theta\big(\exp(\theta)-1\big)\Delta_i^2 .
\end{align*}
For either sign, the absolute value of the exponential difference
is at most $\exp(\theta\Delta_i)-1\le\Delta_i(\exp(\theta)-1)$.
Since $\Delta_i$ does not depend on bit $i$,
\[
 (1-p)\E[Y_i^0\Delta_i^2]=\E[\mathbf1_{\{X_i=0\}}Y\Delta_i^2].
\]
We sum over $i$ and use the bound on the squared differences to
obtain $\Ent Y\le pV\theta(\exp(\theta)-1)\E Y$.
Let $H(\theta)$ be the left side of~\eqref{eq:entropy}. Then
$\theta H'(\theta)-H(\theta)=\Ent Y/\E Y$ and
\[
    \left(\frac{H(\theta)}{\theta}\right)'
    \le pV\frac{\exp(\theta)-1}{\theta}\le pV\exp(\theta).
\]
Since $Z-\E Z$ is centred, $H(\theta)/\theta$ tends to zero as
$\theta$ tends to zero. The result follows upon integration from
zero to $\theta$.
\end{proof}

\subsection{Block size and overlap}

We work along an arbitrary sequence with $mp\to\infty$.
For the first assertion of Theorem~\ref{thm:sets}(a), we take the
stated $r\ge2$ and set $R=\lfloor2(A-\ln A-10)/\lambda\rfloor$.
For the fixed-$r$ assertion, we also assume $qm^{2/r}\to\infty$
and set $R=r$. In both cases we put
\[
 u=\min\{A,R\},\qquad b=\floor{\frac{m}{2R}},\qquad
 g=R-r+1,\qquad \rho=\frac Rm\exp(\lambda R/2).
\]
In the first case, the choice $R=r$ would give only $g=1$.
For small $p$, the ratio $1/r$ can be much smaller than $1/A$.
Our choice guarantees $g/R\ge1/A$, so each block spans at least
$R/A$ edges when $\alpha(G)<r$.
For all sufficiently large $m$ along either sequence, we have
\begin{equation}\label{eq:scales}
 \lambda R\le2A,\qquad pR\le2u,\qquad
 g/R\ge 1/u,\qquad \rho\le 2\exp(-10).
\end{equation}
In the first case, the two floor functions give
$g\ge\max\{1,2/\lambda\}$. Thus $g/R\ge\max\{1/R,1/A\}$.
We also have $pR\le\lambda R\le 2A$ and $pR\le R$. The definition
of $R$ gives
\[
                 \rho\le(pR/A)\exp(-10).
\]
In the second case, $r$ is fixed, $u=R$ eventually and
$\rho=R(qm^{2/R})^{-R/2}\to0$. If $p\le1/2$, then $\lambda R$
is bounded. If $p>1/2$, then $\ln m-\lambda R/2\to\infty$ and
$A\ge\ln m-\ln 2$. Thus the first inequality in~\eqref{eq:scales}
also holds in the second case. In either case $\rho\to0$ on every
subsequence with bounded $R$. Finally, $R/m\le2A\exp(-A)=o(1)$
and $bR\sim m/2$.

Let $\mathcal W$ consist of the ordered $b$-tuples of disjoint
$R$-subsets of $[m]$. A packing $P\in\mathcal W$ \emph{tests} the
pairs within its blocks. For two independent uniform packings
$P,P'$, let $J=J(P,P')$ count the pairs that both packings test.
We use the moment
\[
             \beta=\lambda+1/R,\qquad
             B=\E_{\rm pack}\exp(\beta J).
\]
The usual second moment counts pairs of successful packings.
For two packings with $J$ common tests, the probability that both
succeed is $q^{-J}=\exp(\lambda J)$ times the product of their
success probabilities. We include the extra factor $\exp(J/R)$
to control the overlap among successful packings in the proof of
Theorem~\ref{thm:sets}(a).

\begin{lemma}\label{lem:overlap}
With the parameters above,
\begin{equation}\label{eq:overlap}
                     \ln B=o\big(m\exp(-u/8)\big).
\end{equation}
\end{lemma}

\begin{proof}
We bound $\ln B$ one block at a time. Fix $P$ and draw the blocks
of $P'$ successively. Before each draw we condition on the entire
history. Of the $M\ge m/2$ remaining vertices, let $n_i\le R$
denote the number in block $i$ of $P$. The next block is a uniform
$R$-set of the remaining vertices. We write $J_0$ for the number of
common tests that it contributes and $I_v$ for the indicator that
the draw includes vertex $v$. Then
\[
           \exp(\beta J_0)=
           \prod_{\{v,w\}}\big(1+(\exp(\beta)-1)I_v I_w\big),
\]
where the product runs over all available pairs that $P$ tests.
The expansion has nonnegative coefficients, and $I_v^k=I_v$ for
$k\ge1$. For any $\ell$ distinct specified vertices, the conditional
probability that the draw includes them all is zero if $\ell>R$.
If $\ell\le R$, this probability is
\[
            \prod_{j=0}^{\ell-1}\frac{R-j}{M-j}\le(R/M)^\ell.
\]
Now suppose that we select each vertex independently with
probability $R/M$. Since all coefficients are nonnegative, this
experiment gives an upper bound on the expectation of each term.
The intersection sizes in this experiment are independent random
variables $X_i\sim\operatorname{Bin}(n_i,R/M)$. It follows that
\begin{equation}\label{eq:comparison}
 \E\big[\exp(\beta J_0)\mid\text{history}\big]
        \le \prod_{i=1}^b\E\exp\left(\beta\pair{X_i}\right).
\end{equation}

For one factor in~\eqref{eq:comparison}, write $X=X_i$ and
$w=n_i R/M\le2R^2/m$. We claim that there is a deterministic
$\varepsilon_m=o(\exp(-u/8))$ such that for every history and
every $i$,
\begin{equation}\label{eq:single}
           \ln\E\exp\left(\beta\pair X\right)\le\varepsilon_m w .
\end{equation}
The mean $w$ need not be small. For example, when $mp=\ln m$
in the first case, the first draw has
$w=R^2/m\sim4m(\ln\ln m)^2/(\ln m)^2\to\infty$.
We bound the logarithm of the moment directly so that the estimate
also covers large $w$. We treat three ranges of $X$ separately.

\step{Small intersections}
For $\ell\le R\exp(-A/4)$ or $\ell=1$, the bound
$\beta R/2\le A+1/2$ gives $\beta\binom{\ell}{2}\le\delta\ell$
where $\delta=(A+1)\exp(-A/4)$. The contribution of these values
to the moment is at most
\[
  \E\exp(\delta X)=\left(1+\frac RM(\exp(\delta)-1)\right)^{n_i}
                    \le\exp\big(w(\exp(\delta)-1)\big).
\]
Here $\exp(\delta)-1=O(A\exp(-A/4))=o(\exp(-u/8))$.
The logarithm of the upper bound is linear in $w$ even when
$w\delta$ tends to infinity.

\step{Intermediate intersections}
For all remaining values $2\le\ell\le R$, the binomial coefficient
bound gives
\begin{equation}\label{eq:tail}
 \Prob(X=\ell)\exp\left(\beta\pair\ell\right)
 \le \frac{\e w}{\ell}
    \left(\frac{\e w}{\ell}\exp(\beta\ell/2)\right)^{\ell-1}.
\end{equation}
For $R\exp(-A/4)<\ell\le R/2$, the base in~\eqref{eq:tail} is at most
\[
  2\e\frac Rm\exp(A/4)\exp(A/2+1/4)
      \le 4\exp(5/4) A\exp(-A/4)=:a_m.
\]
Since $a_m\to0$, we may sum the geometric series from $\ell=2$
onwards for all sufficiently large $m$. This range contributes at
most $\e w a_m/(1-a_m)=o(\exp(-u/8))w$.

\step{Large intersections}
When $\ell>R/2$ and $\ell\ge2$, the same base is at most
\[
       4\exp(3/2)\frac Rm\exp(\lambda R/2)
          =:L_m\le 8\exp(-17/2)<\exp(-6).
\]
Since $\ell-1\ge\lfloor R/2\rfloor\ge R/3$, the contribution is
at most $\e w L_m^{\lfloor R/2\rfloor}/(1-L_m)$. If $R\to\infty$,
the coefficient of $w$ is $O(\exp(-2R))=o(\exp(-u/8))$.
If $R$ stays bounded, then $L_m=4\exp(3/2)\rho\to0$ and $u\le R$.
These estimates cover arbitrary sequences of $R$ because every
subsequence has a further subsequence of one of these two types.

For $x,y\ge0$ we have $\exp(x)+y\le\exp(x+y)$. This inequality
combines the three bounds and gives~\eqref{eq:single} without
an expansion in powers of $w$. Since $\sum_i n_i\le M$, the means
in~\eqref{eq:comparison} sum to at most $R$. Thus the conditional
moment for each draw is at most $\exp(\varepsilon_m R)$. We apply
the tower property over the $b$ draws and obtain
$\ln B\le bR\varepsilon_m$, as claimed.
\end{proof}

\subsection{From successful packings to a lower tail}

\begin{proof}[Proof of Theorem~\ref{thm:sets}(a)]
For a probability distribution $\pi$ on $\mathcal W$, let $a_e(\pi)$
be the probability that a draw tests pair $e$. Two independent draws
from $\pi$ have expected overlap $T(\pi)=\sum_e a_e(\pi)^2$.
If $\pi$ assigns all its mass to one successful packing, then
$T(\pi)=b\binom R2$. We seek a distribution on successful packings
with a smaller expected overlap. Put $V=R\ln(2B)$. We first show
that with probability at least $1/(2B)$ there is such a distribution
with $T(\pi)\le V$. We then use this bound to control the effect
of adding edges.

Let $X_e$ be the indicators of present edges in $G=G(m,p)$.
Each packing tests $N=b\binom R2$ pairs. Let $Y$ count successful
packings, so $\E Y=|\mathcal W|q^N>0$. If $Y>0$, we take $\pi_G$
to be the uniform distribution on successful packings and put
$T_G=T(\pi_G)$. Otherwise we set $T_G=0$. Conditional on $G$,
Jensen's inequality gives
\[
 Y^2\exp(T_G/R)
       \le\sum_{P,P'\ {\rm successful}}\exp\big(J(P,P')/R\big),
\]
where the ordered pairs include $P=P'$. A given pair succeeds
jointly with probability $q^{2N-J(P,P')}$, so
\begin{equation}\label{eq:sizebias}
 \E\big[Y^2\exp(T_G/R)\big]
       \le |\mathcal W|^2q^{2N}B=(\E Y)^2B .
\end{equation}
By Cauchy--Schwarz,
\[
 (\E Y)^2\le\E\big[Y^2\exp(T_G/R)\big]\,
            \E\big[\mathbf1_{\{Y>0\}}\exp(-T_G/R)\big].
\]
The second factor is at least $1/B$ by~\eqref{eq:sizebias}.
On $T_G>V$ its integrand is at most $1/(2B)$.
Hence $\Prob(Y>0,\ T_G\le V)\ge 1/(2B)$.

\step{A fixed family of distributions}
If we allowed only successful packings, adding one edge could
make a previously admissible packing fail. We therefore fix the
family $\mathcal P$ of all distributions $\pi$ on $\mathcal W$
with $T(\pi)\le V$, regardless of which packings succeed.
This is a closed subset of the probability simplex. The preceding
probability bound shows that it is nonempty. We define
\[
           Z(X)=\max_{\pi\in\mathcal P}
                    \left(bR-\sum_e a_e(\pi)X_e\right).
\]
The maximum exists by compactness, and $\Prob(Z=bR)\ge1/(2B)$.
If $\alpha(G)<r$, each block spans at least $g=R-r+1$ edges.
Every packing then tests at least $bg$ present edges, so $Z\le bR-bg$.

Fix $X$ and choose a maximiser $\pi_X$. For every absent edge $e$,
the same distribution is feasible at $X+\mathbf1_e$. By monotonicity,
\[
            Z(X)-a_e(\pi_X)\le Z(X+\mathbf1_e)\le Z(X),
\]
where $\mathbf1_e$ is the unit vector at $e$. For each two-point
difference we apply this bound at the configuration in which $e$
is absent. Thus $0\le\Delta_e\le1$.
Since a \emph{single} maximiser $\pi_X$ gives the bound
$\Delta_e\le a_e(\pi_X)$ for every absent edge at $X$, we have
$\sum_{e:X_e=0}\Delta_e^2\le T(\pi_X)\le V$.

\step{Separating the two events}
To use the gap of at least $bg$ without first estimating $\E Z$,
we take a copy $Z'$ of $Z$ independent of $G$. The events
$\alpha(G)<r$ and $Z'=bR$ occur together with probability at least
$\Prob\{\alpha(G)<r\}/(2B)$ and imply $Z'-Z\ge bg$. We apply the
exponential Markov inequality and Lemma~\ref{lem:entropy} with
opposite signs for $Z'$ and $Z$. The means cancel, so
\[
 \frac{\Prob\{\alpha(G)<r\}}{2B}
 \le\Prob\{Z'-Z\ge bg\}
 \le\exp\big(-\theta bg+2pV\theta(\exp(\theta)-1)\big).
\]
We choose $\theta$ so that $\theta bg$ is at least a constant times $m$
and the factor $\exp(\theta)$ does not offset the decay in the
overlap estimate. By~\eqref{eq:scales}, $g/R\ge1/u$. Thus
$\theta=u/16$ gives $\theta bg\ge bR/16\ge m/48$ eventually.
The positive terms in the logarithm of the probability bound
have sum at most
\[
 \ln(2B)\big[1+2pR\theta(\exp(\theta)-1)\big]
  \le \ln(2B)\big[1+(u^2/4)\exp(u/16)\big]=o(m).
\]
Indeed, Lemma~\ref{lem:overlap} gives $\ln(2B)=o(m\exp(-u/8))$
since $u\le\ln m$ and $m\exp(-u/8)\ge m^{7/8}$. Also
$u^2\exp(-u/16)$ is bounded. The factor $p$ in the entropy bound
allows us to use $pR\le2u$ even when $R$ is large. Thus
\eqref{eq:exp} holds with $c=1/96$ for all sufficiently large $m$
along either kind of sequence.

If the first assertion had no absolute threshold, we could choose
a counterexample with $mp\ge j$ for each $j$. The resulting
sequence would contradict the bound we have just proved. For each
fixed $r$, the same argument applies to counterexamples with
$\min\{mp,qm^{2/r}\}\ge j$. A condition on $mp$ alone would not
suffice here. For example, if $q=m^{-3}$, then the graph is
complete with high probability.
\end{proof}

\Needspace{10\baselineskip}
\subsection{A simultaneous bound for all large sets}

\begin{proof}[Proof of Theorem~\ref{thm:sets}(b)]
For fixed $p$ and target $r$, we write
$P_j=\Prob\{\alpha(G(j,p))<r\}$. For $i=o(n)$, the estimate
$P_i\le\exp(-ci)$ alone would give a trivial union bound, since
$\binom ni\ge(n/i)^i$. We therefore apply part~(a) at a smaller
order $m$. The event $\alpha<r$ is hereditary, so the projection
inequality of Bollob\'as~\cite[Theorem~5]{heredity} applies.
We use the form in~\cite[Lemma~3.5]{wz}. It states that
\begin{equation}\label{eq:projection}
                 P_i\le P_m^{\,i(i-1)/(m(m-1))}
                           \qquad(2\le m\le i).
\end{equation}
Indeed, failure on $i$ vertices implies failure on each $m$-subset.
In the product of these failure indicators, each edge coordinate
occurs in $\ell=\binom{i-2}{m-2}$ factors. We integrate over one
coordinate at a time. At each step we apply H\"older's inequality
with exponent $\ell$ to the $\ell$ factors that use this coordinate.
This replaces each of them by its conditional $L^\ell$ norm and
leaves the other factors unchanged. After the last step we obtain
the product of the full $L^\ell$ norms, which is
$P_m^{\binom im/\ell}$. This proves~\eqref{eq:projection}.

If $P_m\le\exp(-cm)$, the exponent in the bound on $P_i$ has
order $i^2/m$. A smaller $m$ improves this exponent but reduces
$A=\ln(mp)$ and can lower the target in part~(a). Since
$\ln\binom ni\le i\ln(\e n/i)$, we make the exponent a large
multiple of $i\ln(\e n/i)$ by taking $m$ to be a small constant
times $i/\ln(\e n/i)$, up to rounding.
Put $\gamma=c/16$. For each set size $i$ let
\[
             H_i=\ln(\e n/i),\qquad m=\floor{\gamma i/H_i}.
\]
For all $i\ge n/D^6$ we have $H_i\le1+6\ln D$. Thus for all
sufficiently large $n$ we have the uniform bound
\[
      mp\ge\frac{\gamma d}{2D^6(1+6\ln D)}\longrightarrow\infty .
\]
Since $\ln H_i\le\ln(n/i)$, it follows that
\[
 D-2\ln(n/i)-\ln(2/\gamma)\le A=\ln(mp)\le D .
\]
Take $C_0=11+\ln(2/\gamma)$. Since $1\le A\le D$ uniformly for
large $n$, we have $A-\ln A-11\ge D-\ln D-2\ln(n/i)-C_0$.
If $r_i\ge2$, part~(a) and monotonicity in the target give
$P_m\le\exp(-cm)$ at $r_i$. If $r_i=1$, the failure probability
is zero. For the fixed target $s$, suppose $i\ge\delta n$ with
$0<\delta\le1$. Then $m=\Omega_\delta(n)$, so $mp\to\infty$ and
$qm^{2/s}\to\infty$. The fixed-size bound applies.

The bounds on $P_m$ hold uniformly over the indicated sizes $i$.
Indeed, otherwise we could choose one exceptional size for each
of infinitely many $n$. In the first case we would have $mp\to\infty$
and $r_i\ge2$ along this sequence. In the second, both $mp$ and
$qm^{2/s}$ would tend to infinity for a fixed $s$. Either case
contradicts part~(a). Thus, for each such $i$, the probability
that some $i$-set fails to contain the required independent set
is at most
\[
 \binom ni\exp\left(-c\,\frac{i(i-1)}{m-1}\right)
              \le\exp(-2iH_i),
\]
since $i(i-1)/(m-1)\ge i^2/m\ge iH_i/\gamma$. In each range the
minimum size tends to infinity and $H_i\ge1$. The sum of the
bounds $\exp(-2i)$ over either range therefore tends to zero.
\end{proof}

\section{The quantitative comparison}\label{sec:rates}

\subsection{Small sets and a lower bound on the chromatic number}

We first verify the sparsity condition in Lemma~\ref{lem:closure}
and bound the chromatic number of induced subgraphs too small for
Theorem~\ref{thm:sets}(b). A first moment estimate for $\alpha(G)$
then gives the required lower bound on $\chi(G)$.

\begin{lemma}\label{lem:inputs}
Suppose $d\to\infty$ and $0<p<1$. With high probability $G=G(n,p)$
satisfies~\eqref{eq:sparse} for $W=d^3$ and
\begin{equation}\label{eq:local}
       \chi(G[S])\le 9(p|S|+D)\qquad(\varnothing\ne S\subseteq[n]).
\end{equation}
If $\lambda=o(D)$, then with high probability
\begin{equation}\label{eq:alpha}
           \alpha(G)\le \ceil{\frac{2(D-\ln D+2+\lambda)}{\lambda}} .
\end{equation}
\end{lemma}

\begin{proof}
For a binomial $X$ of mean $\mu$, the exponential Markov inequality
gives $\Prob(X\ge y)\le(\e\mu/y)^y$ for $y>\mu$.
For $1\le u\le3\lfloor n/d^3\rfloor$ the mean edge count of a fixed
$u$-set is at most $u^2p/2\le3u/(2d^2)$. The probability that some
such set of size $u$ spans at least $2u$ edges is at most
\[
  \binom nu(\e up/4)^{2u}
     \le \left(\frac{\e^3d^2u}{16n}\right)^u
     \le \left(\frac{3\e^3}{16d}\right)^u.
\]
The sum over $u$ is $o(1)$ even if the range is empty.

For an arbitrary $u\ge1$, put $x=pu$. The probability that some
$u$-set spans at least $4(x+D)u$ edges is at most
\[
       \left[\frac{\e d}{x}
       \left(\frac{\e x}{8(x+D)}\right)^{4(x+D)}\right]^u .
\]
For $x\ge1$ the base is at most $\e d(\e/8)^{4D}=o(1)$.
For $0<x<1$ we obtain the same bound because
$(x/(x+D))^{4(x+D)}\le x$ for all sufficiently large $n$.
The sum over $u$ tends to zero. Thus, with high probability, for
every $S$ each nonempty induced subgraph of $G[S]$ has average
degree less than $8(p|S|+D)$. We repeatedly delete a vertex of
minimum degree and then colour the vertices greedily in reverse
order. This proves~\eqref{eq:local}.

For~\eqref{eq:alpha}, take $j$ one larger than the right-hand side.
Since $\lambda=o(D)$, we have $j\to\infty$. Also $j=o(n)$ because
$\lambda\ge p$ and $D=o(d)$. We have $j\ge D/\lambda$ eventually
and $\lambda/p\le\exp(\lambda)$
since $\exp(\lambda)-1\ge\lambda$. Hence
\[
   \ln\frac{\e n}{j}\le D-\ln D+1+\ln(\lambda/p)
                         \le D-\ln D+1+\lambda .
\]
Since $\lambda(j-1)/2\ge D-\ln D+2+\lambda$, the expected number
$\binom nj q^{\pair j}$ of independent $j$-sets is at most
$\exp(-j)=o(1)$.
\end{proof}

\subsection{Choosing the independent set by weight}

Suppose $\lambda=o(D)$. We work on the event that the conclusions
of Theorem~\ref{thm:sets}(b) and Lemma~\ref{lem:inputs} both hold.
We set
\[
        K=\ceil{\frac{2(D-\ln D)}{\lambda}},\qquad W=d^3 .
\]
Here $K\to\infty$, $K\lambda\sim2D$ and $n/K\ge d/(3D)$ eventually.
If Painter colours $K$ vertices, we can leave all surviving weights
unchanged. Suppose no independent $K$-set is available. A heaviest
independent set maximises the weight we can redistribute. However,
\eqref{eq:step} requires a potential increase of at least
$1-|I|/K$ for each vertex in $U\setminus I$. A larger set can
reduce this requirement even
if it has less weight. We maximise the ratio of the weight removed
to the required increase.

\begin{lemma}\label{lem:weight}
Let $\varnothing\ne U\subseteq V(G)$ have weights $1\le w_v<W$
of sum at most $n$. If $\alpha(G[U])<K$, put
\[
 M=\max_{\substack{\varnothing\ne I\subseteq U\\ I\ {\rm independent}}}
              \frac{\sum_{v\in I}w_v}{1-|I|/K}.
\]
Then for an absolute constant $C$ and all sufficiently large $n$,
\begin{equation}\label{eq:mass}
              \sum_{v\in U} w_v^{5/4}
              \le C M\,\frac{n(1+\lambda)}{KD}.
\end{equation}
\end{lemma}

\begin{proof}
We order the weights so that $w_1\ge\cdots\ge w_{|U|}$.
Then $w_i\le n/i$. For $i\ge t=\lceil n/D^6\rceil$, the first
$i$ vertices contain an independent $r_i$-set by~\eqref{eq:ri}.
Since $\ln(n/i)\le6\ln D$ and $\lambda=o(D)$, we have $r_i\ge K/2$
uniformly for large $n$. The hypothesis on $U$ gives $r_i<K$
whenever such an index occurs. The set has weight at least
$r_iw_i$, so the definition of $M$ gives
\[
 w_i\le M\left(\frac1{r_i}-\frac1K\right)
     \le \frac{C_1 M}{KD}\big(1+\lambda+\ln(n/i)\big).
\]
The second inequality uses $K-r_i\le 2+2(2\ln(n/i)+C_0)/\lambda$.

\Needspace{7\baselineskip}
The bound $\ln(n/i)\le6\ln D$ suffices to show that $r_i\ge K/2$.
For bounded $\lambda$, however, the same bound would introduce an
extra factor of $\ln D$ in our estimate of the sum. We therefore
retain the dependence on $i$ and use $w_i^{1/4}\le(n/i)^{1/4}$.
Since
$1+\lambda+\ln(n/i)\le(1+\lambda)(1+\ln(n/i))$, it suffices to
estimate the sum
\[
 \sum_{i=1}^n(n/i)^{1/4}(1+\ln(n/i))
           \le n\int_0^1 x^{-1/4}(1+\ln(1/x))\,dx=O(n).
\]
The indices $i\ge t$ thus contribute $O(Mn(1+\lambda)/(KD))$.

For $i<t$ we apply~\eqref{eq:local} to the first $i$ vertices.
Every independent set in $U$ has weight at most $M$, so
$\sum_{j\le i}w_j\le9M(pi+D)$. For $i<t$ with $i\le D/p$,
this sum is at most $18MD$. Since $w_j^{1/4}\le W^{1/4}$, these
indices contribute at most $18MD W^{1/4}$ to the left side
of~\eqref{eq:mass}. For $D/p<i<t$ we have $w_i\le18Mp$, so their
contribution is at most
\[
          18Mp\sum_{i<t}(n/i)^{1/4}
             =O(Mp n^{1/4}t^{3/4})=O(Md/D^{9/2}).
\]
Both bounds are $o(Md/D^2)$, and $d/D^2\le3n/(KD)$.
\end{proof}

\begin{proof}[Proof of~\eqref{eq:second} and the additive bound]
Take $C$ as in Lemma~\ref{lem:weight} and put
\[
       \tau=\frac{KD}{Cn(1+\lambda)},\qquad
       F(w)=\frac{12}{\tau}\big(1-w^{-1/4}\big),\qquad L=12/\tau .
\]
A multiplicative weight update suggests a logarithmic potential.
However, $\tau^{-1}\ln w$ already reaches $3D/\tau$ at $w=W$.
Our choice of $F$ gives the bound $12/\tau$ on the whole interval
$[1,\infty)$. Its derivative $F'(w)=3w^{-5/4}/\tau$ decays faster
than $1/(\tau w)$, so we use an increment proportional to $w^{5/4}$
to compensate. This explains the power in Lemma~\ref{lem:weight}.

Let $U$ be as in Lemma~\ref{lem:closure}. If $U$ contains an independent
$K$-set, we choose it and leave the surviving weights unchanged.
Otherwise we choose a maximiser $I$ in Lemma~\ref{lem:weight}.
We put $\theta=1-|I|/K$ and set
\[
                  w'_v=w_v+\tau\theta w_v^{5/4}
                       \qquad(v\in U\setminus I).
\]
By~\eqref{eq:mass}, the total increase is at most
$\theta M=\sum_{v\in I}w_v$. Also
$\tau W^{1/4}=O(D^2/d^{1/4})=o(1)$, so $w'_v\le2w_v$.
We integrate over the entire step, even when $w'_v\ge W$, to obtain
\[
 F(w'_v)-F(w_v)=\frac3\tau\int_{w_v}^{w'_v}x^{-5/4}\,dx
                \ge3\cdot2^{-5/4}\theta\ge\theta.
\]
Thus~\eqref{eq:step} holds and Lemma~\ref{lem:closure} yields
\[
   \paint(G)\le \frac nK+\frac{12}{\tau}+6
          =\frac nK\left(1+O\left(\frac{1+\lambda}{D}\right)\right).
\]
To compare this upper bound with the lower bound on $\chi(G)$, we
put both estimates in the form of~\eqref{eq:second}. The bound on
$\paint(G)$ and $\lambda K/2\ge D-\ln D$ give the leftmost inequality
below. The rightmost follows from $\chi(G)\ge n/\alpha(G)$
and~\eqref{eq:alpha}. Thus
\[
 D-\ln D-O(1+\lambda)
       \le\frac{n\lambda}{2\paint(G)}
       \le\frac{n\lambda}{2\chi(G)}
       \le D-\ln D+O(1+\lambda).
\]
This proves~\eqref{eq:second}. The two middle quantities differ by
$O(1+\lambda)$ and their product is asymptotic to $D^2$. We subtract
their reciprocals and multiply by $n\lambda/2$ to obtain
\[
          0\le\paint(G)-\chi(G)
                  =O\left(\frac{n\lambda(1+\lambda)}{D^2}\right).
\]
For $p\le1-\eps$ the stated bound follows from
$\lambda\le p/(1-p)\le p/\eps$.
\end{proof}

\subsection{The uniform ratio bound}

When $\lambda=o(D)$, \eqref{eq:second} gives
$\paint(G)/\chi(G)=1+O((1+\lambda)/D)$ with high probability.
If, in addition, $\ln D=o(\lambda)$, this bound is weaker
than~\eqref{eq:ratio}. We apply
the strategy of Section~\ref{sec:queue} whenever $40\ln
D<\lambda<\infty$. In
Corollary~\ref{cor:packing} the packing number cancels from the gap
bound, so we can control the gap through $t$ and $z_{s+2}$ alone.
For any integer $j\ge2$ and $0<p<1$, we count independent $j$-sets
to obtain
\begin{equation}\label{eq:z}
  \E z_j(G)\le j\binom nj q^{\pair j}
       \le \frac{n}{(j-1)!}
           \exp\big((j-1)(\ln n-\lambda j/2)\big).
\end{equation}

\begin{proof}[Proof of the ratio bound in Theorem~\ref{thm:main}]
If $p=1$, then $G$ is complete and $\chi=\paint=n$, since
Painter can always colour one vertex per round. If
$\lambda\le40\ln D$, then $\lambda=o(D)$ along these indices and
\eqref{eq:second} gives a ratio of at most $1+O((1+\lambda)/D)$.

Suppose now that $40\ln D<\lambda<\infty$. As $s$ increases,
$z_{s+2}$ cannot increase, but the condition that every $t$-set
contain an independent $s$-set becomes more restrictive. We take
\[
  t=\ceil{n/D^6},\qquad h=t-1,\qquad
  s=\max\left\{1,\floor{\frac{2(D-14\ln D)}{\lambda}}\right\}.
\]
This choice allows $s$ to grow. For $i\ge t$ we have
$\ln(n/i)\le6\ln D$. Once $\ln D\ge C_0$, the definition
in~\eqref{eq:ri} gives $r_i\ge s$. Thus with high probability
every such offer contains an independent $s$-set. Also $p>1/2$
eventually and $s+2\ge 2(D-14\ln D)/\lambda+1$. Hence
\[
 \ln n-\lambda(s+2)/2
    \le \ln 2+14\ln D-\lambda/2\le -5\ln D .
\]
By~\eqref{eq:z}, $\E z_{s+2}\le nD^{-10}$ since $s+1\ge2$.
Markov's inequality gives $z_{s+2}\le n/D^4$ with high probability.
On these events, Corollary~\ref{cor:packing} gives
\begin{align*}
 0\le \paint(G)-\chi(G)&\le z_{s+2}/s+h+2\sqrt{hn}=O(n/D^3),\\
 \chi(G)&\ge (n-z_{s+2})/(s+1)=\Omega(n/D),
\end{align*}
where $s=O(D)$. This gives the stronger ratio bound
$1+O(D^{-2})$ in this range.

In each range the failure probability tends to zero along any
infinite subsequence. A common constant gives~\eqref{eq:ratio}
even if $p$ crosses the boundaries infinitely often.
\end{proof}

The factor $\ln D$ in the numerator of~\eqref{eq:ratio} arises
because we use the weight bound up to $\lambda=40\ln D$.
We do not know whether this uniform rate is optimal.

\subsection{The first-order comparison}\label{sec:qualitative}

If we ask only whether $\paint(G)/\chi(G)\to1$ in probability,
we can bypass Theorem~\ref{thm:sets}. For large independent sets
we can now use a single target size and let the relative loss tend
to zero after taking the limit in $n$. For bounded class sizes
we can allow an error of $\op(n)$. The two estimates of Wang and
Zeng below suffice for these purposes.

First suppose $\lambda=o(D)$ and fix $0<\delta<1$.
By~\cite[Lemma~3.2]{wz}, with high probability every set $U$ of
size at least $n/D^4$ contains an independent set of size
$K=\lfloor(1-\delta)2D/\lambda\rfloor$. In Lemma~\ref{lem:closure}
Painter can colour this independent set and leave the remaining
weights unchanged.

For smaller $U$ we adapt Zhu's weight argument~\cite[Theorem~11]{zhu}.
Zhu starts with a fixed colouring of the graph. We use~\eqref{eq:local}
to partition the current set $U$ into
$B_0=\lceil9(d/D^4+D)\rceil$ independent classes. Some classes may be
empty. Painter colours a heaviest class, which removes at least a
$1/B_0$ fraction of the weight. We then multiply the remaining
weights by $\rho_0=B_0/(B_0-1)$. For $W=d^3$ we set
$L=\lceil\log_{\rho_0} W\rceil$ and
$F(w)=\min\{L,\lfloor\log_{\rho_0} w\rfloor\}$. Then
$F(\rho_0 w)=F(w)+1$ for $w<W$. Thus~\eqref{eq:sparse}
and~\eqref{eq:step} hold with high probability by
Lemma~\ref{lem:inputs} and the preceding rule. The cost beyond
$n/K$ is $O(B_0D)=o(d/D)$. We now use the lower bound on $\chi$
from~\eqref{eq:alpha} and let $\delta$ tend to zero. This proves
the first-order comparison in this case.

Now consider a subsequence on which $p<1$ and
$2D/\lambda\to b<\infty$. We choose the class size as in the
list colouring proof~\cite[Section~5.2]{wz} and put
$s=\max\{1,\lfloor b\rfloor-1\}$. Since $D\sim\ln n$ and $b<s+2$,
we have $qn^{2/(s+2)}\to0$. If $s\ge2$, then $b>s$, so
$qn^{2/s}\to\infty$.

The two parts of Wang and Zeng's Lemma~5.1~\cite{wz} now control
the two error terms in our packing bound. The first part at size
$s+2$ gives $z_{s+2}=\op(n)$. For $s\ge2$ and each fixed $\delta>0$,
the second part at size $s$ allows us to take $t=\lceil\delta n\rceil$
in Corollary~\ref{cor:packing} with high probability. For $s=1$ every
singleton is independent, so we take $t=1$. As we let $\delta$
tend to zero, we obtain a gap of $\op(n)$, while $\chi=\Omega(n)$
with high probability. Every subsequence with $p<1$ has a further
subsequence on which $2D/\lambda$ tends to a finite limit or to
infinity. Thus the two comparisons suffice.

\Needspace{12\baselineskip}
\section{Fixed class sizes and critical windows}\label{sec:dense}

\subsection{A fixed-size estimate}

We now estimate each parameter separately, so we retain the packing
number in~\eqref{eq:sandwich}. For $s\ge2$ and $t=\lceil\delta n\rceil$
with fixed $\delta>0$, the term $2\lfloor\sqrt{(t-1)n}\rfloor$ is
linear in $n$. To obtain the error in the critical window, we give
an explicit $t=o(n)$ for which, with high probability, every
$t$-set contains an independent $s$-set.

We use Janson's inequality~\cite{janson} in the same form as Wang
and Zeng~\cite[Lemma~5.2]{wz}, who apply it to sets of size at least
$\delta n$ for fixed $\delta>0$. We include the short derivation.
Consider a finite family of events $A_i$ on independent Bernoulli
coordinates. Each event requires all bits in a specified nonempty
set to be one. We write $i\sim j$ if the two coordinate sets meet,
and we put
\[
 \mu=\sum_i\Prob(A_i)>0,\qquad
 \overline\Delta=\sum_{i\sim j}\Prob(A_i\cap A_j)
\]
where the sum is ordered and includes the diagonal. Then
\begin{equation}\label{eq:janson}
        \Prob\left(\bigcap_i A_i^c\right)
                   \le\exp\left(-\frac{\mu^2}{2\overline\Delta}\right).
\end{equation}

Increasing functions of independent bits are nonnegatively
correlated. For one bit their covariance is the product of their
increments and the variance of the bit. For the induction step we
condition on the last bit. The conditional covariance is nonnegative
by induction, and the conditional means are increasing functions
of the last bit. The one-bit case gives a nonnegative covariance
for these means. The law of total covariance completes the induction.
If we negate both functions, we obtain the same conclusion for
decreasing functions. If we negate just one, we see that an
increasing event and a decreasing event are nonpositively correlated.

Fix an order on the events. Let $B_i$ be the event that none of
the earlier events with coordinate sets disjoint from that of $A_i$
occur. Let $C_i$ be the event that none of the other earlier events
occur. We may assume that the probability of avoiding all the events
is positive. Since $A_i$ is independent of $B_i$, the preceding
correlation inequality gives
\begin{align*}
 \Prob(A_i\mid B_i\cap C_i)
 &\ge\Prob(A_i\cap C_i\mid B_i)\\
 &\ge\Prob(A_i)-\sum_{j<i,\ j\sim i}\Prob(A_i\cap A_j\mid B_i)\\
 &\ge\Prob(A_i)-\sum_{j<i,\ j\sim i}\Prob(A_i\cap A_j).
\end{align*}
We multiply the conditional probabilities of avoidance and use
$1-x\le\exp(-x)$. Each overlapping pair with distinct indices
appears once in the sum over $j<i$, so the product is at most
$\exp(-\mu+(\overline\Delta-\mu)/2)$.
We now give each event a distinct additional independent bit of
mean $u$ and require this bit to be one as well. If none of the
original events occur, then none of the smaller events occur.
For the smaller events the bound is
$\exp(-u\mu+u^2(\overline\Delta-\mu)/2)$. The choice
$u=\mu/\overline\Delta\le1$ gives~\eqref{eq:janson}.

Fix $s\ge2$ and a set of $t\ge2s$ vertices, and suppose $q>0$.
We take the missing-edge indicators on this set as coordinates.
Each event specifies that a particular $s$-set is independent.
Then $\mu=\binom ts q^{\binom s2}$. Two such events share a required
pair precisely when their vertex sets share $j\ge2$ vertices.
Consequently
\begin{equation}\label{eq:fixed}
 \frac{\overline\Delta}{\mu^2}
 =\sum_{j=2}^s\frac{\binom sj\binom{t-s}{s-j}}{\binom ts}
                         q^{-\binom j2}
 \le\frac{C_s}{t}\sum_{j=2}^s\frac1{t^{j-1}q^{\binom j2}}.
\end{equation}
For $qt^{2/s}\to\infty$, each denominator
$(qt^{2/j})^{\binom j2}$ diverges. This proves the
$\exp(-\omega(t))$ bound mentioned after Theorem~\ref{thm:sets}.
In the critical window we use these denominators to choose $t$
for the union bound over all $t$-sets.

\Needspace{10\baselineskip}
\subsection{Approximation by the packing number}

For $s=1$, the packing number $\nu_2$ is the matching number of
the complement. This gives a direct link with the ordinary colouring
bound of Surya and Warnke~\cite[proof of Theorem~9, (14)]{sw}.
For $n^{-2}=o(q)$ and $q=O(1/n)$ they use
$n-\nu_2-Y\le\chi\le n-\nu_2$, where $Y=\sum_{i\ge3}iX_i$ and
$X_i$ counts independent $i$-sets.

Every vertex counted by $Y$ belongs to an independent triple.
In Corollary~\ref{cor:packing} with $s=t=1$, we replace $Y$ by
$z_3$ and thus count each vertex only once. The strategy for
pairs and singletons gives the same upper bound $n-\nu_2$ for
$\paint$.

\begin{proof}[Proof of Theorem~\ref{thm:dense}]
Put $z=z_{s+2}(G)$. For any fixed $j\ge2$,
\[
                 \E z_j\le j\binom nj q^{\binom j2}
                           \le jn(qn^{2/j})^{\binom j2}.
\]
Hence $z=\op(n)$. For $s=1$ we take $t=1$ in~\eqref{eq:sandwich}.
For $s\ge2$ and any fixed $0<\delta<1$, Theorem~\ref{thm:sets}(b)
allows us to take $t=\lceil\delta n\rceil$ with high probability.
The upper error in~\eqref{eq:sandwich} is then at most
$(\delta+2\sqrt\delta)n$ and the lower error is at most $z/s$.
Since we may choose $\delta$ arbitrarily small, this
proves~\eqref{eq:packing}. When $qn^{2/(s+1)}\to0$, we also have
$\nu\le z_{s+1}=\op(n)$, so both parameters have the stated
asymptotic behaviour.

\step{The critical window}
Assume $a\le qn^{2/(s+1)}\le A_*$. The first moment now gives
$\E z=O_{s,A_*}(1)$, since $n^{s+2}q^{\binom{s+2}2}=O_{s,A_*}(1)$.
For $s=1$, a maximum packing of pairs and the remaining singletons
form $n-\nu_2$ classes. The strategy for these classes
in~\cite[Theorem~2.2]{kklz} gives the online upper bound in
\[
                 n-\nu_2-z_3\le\chi\le\paint\le n-\nu_2.
\]
For the lower bound we delete the $z_3$ vertices.
Since $z_3=\Op(1)$, the deviations of $\chi$ and $\paint$ from
$n-\nu_2$, as well as the gap $\paint-\chi$, are $\Op(1)$.

\Needspace{9\baselineskip}
For $s\ge2$, a smaller $t$ reduces the upper error
in~\eqref{eq:sandwich}. At $t$ of order $n^{s/(s+1)}$, however,
the denominator $t^{s-1}q^{\binom s2}$ for $j=s$ in~\eqref{eq:fixed}
is only of constant order. To sum the failure probabilities over
at most $n^t$ sets, we increase this denominator to a sufficiently
large multiple of $\ln n$. This gives the choice
\[
          t=\ceil{B n^{s/(s+1)}(\ln n)^{1/(s-1)}}
\]
where $B>0$ is a sufficiently large constant that depends on $s,a$.
For $2\le j\le s$, the denominators in~\eqref{eq:fixed} satisfy
\[
 t^{j-1}q^{\binom j2}\ge
 B^{j-1}a^{\binom j2}
 n^{(s-j)(j-1)/(s+1)}(\ln n)^{(j-1)/(s-1)}.
\]
For $j<s$ this lower bound grows faster than $\ln n$. For $j=s$
we can make the coefficient of $\ln n$ arbitrarily large by our
choice of $B$. Thus $\overline\Delta/\mu^2\le 1/(4t\ln n)$ for
all sufficiently large $n$. By~\eqref{eq:janson}, a fixed $t$-set
contains no independent $s$-set with probability at most
$\exp(-2t\ln n)$. The probability that some $t$-set fails is at
most $n^t\exp(-2t\ln n)=o(1)$. Every larger set contains a $t$-set.
We also have $z\le\ln n$ with high probability.
Hence~\eqref{eq:sandwich} gives~\eqref{eq:window}. The dominant
term is $O(\sqrt{tn})$.

\step{Replacing the packing by its mean}
If we exposed the edges one at a time, a bound of one on each
change would give only $\Var(\nu)\le\binom n2$. We group the edges
into $n$ independent blocks. Block $i$ consists of the edges from
vertex $i$ to its predecessors. Changing a whole block still changes
$\nu$ by at most one. Indeed, we can delete the one member of a
packing that covers $i$, if any. The rest is valid in both graphs.
We expose the blocks in order and couple the two
graphs so that all future blocks agree. Thus the successive
conditional expectations of $\nu$ have increments of absolute
value at most one. Distinct increments are orthogonal because
the later one has conditional mean zero given the earlier history.
Hence
\[
                   \Var(\nu)\le n,\qquad
                   \nu-\E\nu=\Op(\sqrt n).
\]
For $s\ge2$ the scale in~\eqref{eq:window} grows faster than
$\sqrt n$. The change of centre is therefore negligible in
probability on this scale, so the bound holds with high probability
about $(n-\E\nu)/s$ as well. For $s=1$ the argument gives only
$\Op(\sqrt n)$ about $n-\E\nu_2$.

\step{Separation from both endpoints}
In the critical window, put $j=s+1$. We show that for some
$\eta=\eta(s,a,A_*)>0$, with high probability
\[
           \eta n\le\nu\le (1-\eta)n/j .
\]
By~\eqref{eq:packing}, these bounds keep both parameters a linear
distance from $n/s$ and $n/(s+1)$. Let $X$ count independent
$j$-sets, and let $Y$ count ordered pairs of such sets that share
at least one vertex. This count includes equal pairs.
Then $\E X=\Theta(n)$ and
\[
 \E Y\le C_j\sum_{\ell=1}^j n^{2j-\ell}
                   q^{2\binom j2-\binom\ell2}=O(n),
\]
since the exponent of $n$ in each term is
$2-\ell+\ell(\ell-1)/j=1-(\ell-1)(j-\ell)/j\le1$.
Conditional on the graph, we order the $X$ sets uniformly at
random and retain each set that precedes all the other sets it
meets. The retained sets are disjoint. Let $d(B)$ count the sets
that meet $B$, including $B$ itself. The probability that $B$
comes first among these sets is $1/d(B)$. The expected number
of retained sets is at most $\nu$, so $\nu\ge\sum_B1/d(B)$.
Since $Y=\sum_Bd(B)$, Cauchy--Schwarz gives $X^2\le\nu Y$ even
when $X=0$. We apply Cauchy--Schwarz again, now over the random
graph, to obtain $\E\nu\ge(\E X)^2/\E Y=\Omega(n)$.

For the upper bound, fix a vertex and consider the $j$-sets that
contain it. For each such set, the event that it fails to be
independent is decreasing in the missing-edge indicators. By the
correlation inequality above, the vertex belongs to no independent
$j$-set with probability at least
\[
          (1-q^{\binom j2})^{\binom{n-1}{j-1}}\ge \rho_*>0,
\]
where we used $q^{\binom j2}=O(n^{-(j-1)})$ and
$\ln(1-x)\ge-2x$ for small $x\ge0$. Every packing misses these
vertices, so $j\E\nu\le(1-\rho_*)n$. The variance bound now gives
both linear separations with high probability.
\end{proof}

\subsection{The matching window}\label{sec:matching}

For $s=1$, Theorem~\ref{thm:dense} bounds both the online gap and
the errors in the approximation by $n-\nu_2(G)$. The two colouring
parameters agree with high probability throughout the matching
window. Even when they agree, their common value can differ
from $n-\nu_2(G)$.

\Needspace{9\baselineskip}
\step{Exact equality}
If $nq\le\ln n-3\ln\ln n$, then with high probability
\[
                    \chi(G)=\ch(G)=\paint(G).
\]
By a theorem of Kozik, Micek and Zhu~\cite[Theorem~7 of the preprint]{kmz},
it suffices to show that $\alpha(G)\le3$ and $n\le2\chi(G)$.
These conditions give $\paint(G)=\chi(G)$, and $\ch(G)$ lies
between the two. The first holds with high probability since
$\Prob(\alpha(G)\ge4)\le\binom n4 q^6=o(1)$.
In the matching window, Theorem~\ref{thm:dense} gives the second
condition. Its separation bound assumes that $nq$ stays bounded
above and away from zero. Here $nq$ may tend to zero or infinity.

To cover the full range, we compare the numbers of singleton
classes and classes of size three. Each singleton offsets the extra
vertex in one class of size three.
Let $U$ and $T$ count isolated vertices and triangles in
$H=\overline G$, respectively. Since $nq\le\ln n-3\ln\ln n$ and
$nq^2=o(1)$, we have
\[
 \mu=\E U=n(1-q)^{n-1}\ge(1-o(1))(\ln n)^3,\qquad
 \Var U\le\mu+\frac{q}{1-q}\mu^2=o(\mu^2).
\]
The variance bound uses the fact that two specified vertices
are both isolated with probability $(1-q)^{2n-3}$.
Two distinct triangle indicators are independent unless the
triangles share an edge, so
\[
 \E T=\binom n3 q^3\le(\ln n)^3/6,\qquad
 \Var T=O(n^3q^3+n^4q^5)=O((\ln n)^3).
\]
By Chebyshev's inequality, $U>\tfrac12(\ln n)^3>T$ with high probability.
When $\alpha(G)\le3$, each isolated vertex of $H$ forces a singleton
colour class in $G$, and each class of size three uses a triangle
of $H$. We count the vertices in an optimal colouring and obtain
$n\le2\chi(G)-U+T$. Since $U>T$ with high probability, this gives
the second condition.

\Needspace{8\baselineskip}
\step{The error at the matching centre}
We write $M=\nu_2(G)$ for the matching number of $H$.
We refine the count of Surya and Warnke~\cite[(14)]{sw}. Their
error term counts vertices in independent sets of size at least
three. For each colour class of size at least three, we count the
extra colours it saves beyond the first pair. For every $G$ we obtain
\[
             0\le n-M-\paint(G)\le n-M-\chi(G)\le T .
\]
Corollary~\ref{cor:packing} with $s=t=1$ gives the first inequality.
For the last inequality, we choose one pair from each non-singleton
class of an optimal colouring. These pairs form a matching in $H$.
Each class of size $j\ge3$ saves a further $j-2$ colours and
contains $\binom j3\ge j-2$ triangles of $H$.

Fix $c>0$ and take $q=c/n$. Since $\E T=O(1)$, both errors are
$\Op(1)$. This order is sharp. Let $I$ count components of $H$
isomorphic to $K_3$. A maximum matching uses one edge of each such
component. If we give all three vertices of the component the same
colour, we save one further colour. Thus $n-M-\chi(G)\ge I$.
For fixed $r\ge1$, we write $(x)_r$ for the falling factorial.
We count ordered lists of $r$ disjoint triples to obtain
\[
 \E[(I)_r]=\frac{(n)_{3r}}{6^r}q^{3r}(1-q)^{3r(n-3r)+9\binom r2}
       \longrightarrow \left(\frac{c^3\e^{-3c}}6\right)^r .
\]
By the factorial moment criterion, $I$ has a Poisson limit of
positive mean. For each fixed $B>0$, the probability that $I>B$
is therefore bounded away from zero. Since $\paint(G)=\chi(G)$
with high probability, both errors exceed $B$ with probability
bounded away from zero.

\Needspace{10\baselineskip}
\step{Gaussian fluctuations}
For $q=c/n$ with fixed $c>0$, Glasgow et al.~\cite[Theorem~1.2]{gkss}
proved that $\Var M=\Theta(n)$ and that the standardised matching
number is asymptotically normal. The $\Op(1)$ error above is
negligible on the scale $\sqrt n$, but a bound in probability
alone does not control the variance. The triangle bound gives
the second moment estimate we use to transfer both conclusions.
Each $X\in\{\chi(G),\ch(G),\paint(G)\}$ satisfies
\[
   \Var X\sim\Var M=\Theta(n),\qquad
   \frac{X-\E X}{\sqrt{\Var X}}\xrightarrow{\mathrm d}\mathcal N(0,1).
\]
Indeed, the triangle estimates give $\E T^2=O(1)$, so
$\|X-(n-M)\|_2=O(1)$. Thus the standard
deviations of $X$ and $M$ differ by $O(1)$ and
$(X-\E X)+(M-\E M)=\Op(1)$. The result follows from Slutsky's
theorem and the symmetry of the normal law.

\Needspace{14\baselineskip}
\section{Further questions}

We conclude with two questions about the paint number of random graphs.

\question{The gap between the paint number and the chromatic number}
For fixed $p\in(0,1)$, is $\paint(G)-\chi(G)=o(n/(\ln n)^2)$ with high
probability? Equivalently, does $n/\chi(G)-n/\paint(G)$ tend to zero in probability?

This would sharpen the $O(n/(\ln n)^2)$ bound in Theorem~\ref{thm:main} and extend Heckel's
estimate~\cite[Theorem~1]{heckel} to $n/\paint(G)$. It would also give $\ch(G)-\chi(G)=o(n/(\ln n)^2)$
since $\ch(G)\le\paint(G)$. Wang and Zeng~\cite[Section~6]{wz} discuss the gap between
the choice number and the chromatic number.
Alon, Krivelevich and Sudakov~\cite[after Conjecture~5.2]{aks}
raised the possibility that $\ch(G)=\chi(G)$ with high probability.

\question{The approximation by the packing number in the critical window}
Let $s\ge2$ be a fixed integer and let $c>0$ be fixed. If $q\sim c n^{-2/(s+1)}$,
do we have \mbox{$\paint(G)=(n-\nu_{s+1}(G))/s+\op(\sqrt n)$}?

Surya and Warnke~\cite[p.~13]{sw} asked for the asymptotics of $\chi(G)$ in this window.
For $s=1$, our approximation has error $\Op(1)$. For $s\ge2$, the error bound
in~\eqref{eq:window} exceeds $\sqrt n$, while the variance bound in Section~\ref{sec:dense} gives
$\nu_{s+1}-\E\nu_{s+1}=\Op(\sqrt n)$.

\Needspace{10\baselineskip}
\section*{Use of AI in mathematical research}
The authors jointly developed the initial idea for this work and
directed the research. They used AI tools to explore and check
mathematical arguments and to develop and test the Lean~4 proofs.
The authors reviewed the Lean~4 code and confirmed that the formal
statements of Theorems~\ref{thm:main}--\ref{thm:dense} agree with
those in the paper.

\section*{Use of AI in preparing the manuscript}
The authors used ChatGPT and Codex to assist with drafting and
revising the manuscript. Both authors reviewed and revised the text
and take full responsibility for its content.

\end{document}